\documentclass{amsart}
\usepackage{appendix}
\usepackage{tabularx}
\usepackage[numbers,sort&compress]{natbib}
\usepackage{color}
\usepackage[colorlinks=true,linkcolor=blue,citecolor=blue,urlcolor=blue]{hyperref}
\newtheorem{theorem}{Theorem}[section]
\newtheorem{lemma}[theorem]{Lemma}
\newtheorem{corollary}[theorem]{Corollary}

\theoremstyle{definition}

\newtheorem{prop}[theorem]{Proposition}

\newtheorem{problem}[theorem]{Problem}

\theoremstyle{remark}
\newtheorem{remark}[theorem]{Remark}
\numberwithin{equation}{section}
\allowdisplaybreaks[4]

\newcommand{\ascrA}{\operatorname{ASCR}}
\newcommand{\ascrR}{\mathcal R}

\begin{document}

\title[Asymptotic Scalar Curvature Ratio]{Asymptotic Scalar Curvature Ratio of Ancient Ricci Flows}


\author{Chuanhuan Li}
\address{ Shanghai Institute for Mathematics and Interdisciplinary Sciences (SIMIS), Shanghai 200433, China \newline
${\quad}$ Research Institute of Intelligent Complex Systems, Fudan University, Shanghai 200433, China}
\curraddr{}
\email{chli@simis.cn}
\thanks{}

\author{Yi Li}
\address{Center for Mathematics and Interdisciplinary Sciences, Fudan University, Shanghai 200433, China \newline
${\quad}$ Shanghai Institute for Mathematics and Interdisciplinary Sciences (SIMIS), Shanghai 200433, China}
\curraddr{}
\email{yilicms@simis.cn, yilicms@gmail.com}



\date{}

\dedicatory{}

\begin{abstract}
We prove that the asymptotic scalar curvature ratio of a complete noncompact ancient Ricci flow with bounded nonnegative curvature operator is either zero or infinite. In the finite case, the flow is flat or, up to scaling, a quotient of the product of Hamilton's cigar soliton and a Euclidean space. In dimensions $n\geq3$, positive sectional curvature at a single spacetime point forces the ratio to be infinite, answering Problem~19.25 of \cite{ascr-Book} without any noncollapsing assumption.

\end{abstract}

\maketitle

\section{Introduction}
The geometry at infinity of ancient Ricci flows plays an important role in the study of singularity formation and dimension reduction.
A natural question is how strongly the decay of the scalar curvature
on a single time slice constrains the geometry of the entire flow.
In this paper, we investigate this question at the scale of quadratic
curvature decay.

Let $(M^n,g)$ be a complete noncompact Riemannian manifold with nonnegative scalar curvature. Following Hamilton \cite{HamSing}, the asymptotic scalar curvature ratio is defined by
$$\operatorname{ASCR}(g):=\limsup_{x\to\infty}d_g(p,x)^2R_g(x),$$
where $p\in M$ is a fixed basepoint. This quantity is independent of the choice of $p$ and invariant under constant rescaling of the metric. In particular, its finiteness is equivalent to the quadratic
decay estimate
$$R_g(x)=O\bigl(d_g(p,x)^{-2}\bigr)\qquad\text{as }x\to\infty.$$
Throughout this paper, all manifolds are assumed to be connected unless otherwise stated.

Hamilton \cite[Theorem~19.1]{HamSing} proved that the asymptotic scalar curvature ratio is independent of time along complete noncompact ancient Ricci flows with bounded nonnegative curvature
operator. A natural question is which values this invariant can take. For noncompact $\kappa$-solutions, Perelman's work \cite[\S11]{ascr-Per} yields an infinite asymptotic scalar curvature ratio on every time slice \cite[Theorem~41.2]{ascr-KL}. 

In the K\"ahler setting, Cho and Li \cite[Lemma~6.8]{ChoLi} proved that any noncompact nonflat $\kappa$-solution to the K\"ahler--Ricci flow satisfies
\[
    \liminf_{x\to\infty}
    d_{g(t)}(p,x)^2R(x,t)=+\infty.
\]
Subsequently, Li \cite[Theorems~1.1 and~1.2]{Li} obtained classification results for $\kappa$-noncollapsed ancient K\"ahler--Ricci flows with nonnegative bisectional curvature and for $\kappa$-noncollapsed Type~I ancient Ricci flows with weakly $\mathrm{PIC}_2$.
These results provide further evidence for the rigidity of ancient solutions under noncollapsing assumptions. Chow et al.\ \cite[Problem~19.25]{ascr-Book} posed the following problem.
\begin{problem}\label{problem}
If $(M^n, g(t))$ is a complete noncompact Type II ancient solution with bounded positive curvature operator, then is ${\rm ASCR}(g(t))=\infty$?
\end{problem}

The Type~I and steady gradient soliton cases motivated this problem \cite[Theorems~19.23 and~19.24]{ascr-Book}. In fact, the results of Cheng and Zhang \cite[Theorem~1.2]{ChengZhang} and Lynch and Royo Abrego \cite[Corollary~1.2]{LRA} together exclude complete noncompact
Type I ancient solutions with strictly positive sectional curvature under the curvature bounds considered here. For complete nonflat steady gradient Ricci solitons with nonnegative sectional curvature, Munteanu, Sung and Wang \cite[Corollary~5.5]{MSW} obtained a classification by quotients of the product of Hamilton's cigar soliton and a Euclidean space under the weaker decay assumption $d(p,x)R(x)\to0$.

In this paper, we work directly on the given ancient solution. We establish a dichotomy for the asymptotic scalar curvature ratio and classify all solutions for which it is finite, without assuming noncollapsing or a soliton structure.
\begin{theorem}\label{thm:main}
Let $(M^n,g(t))_{t\in I}$, $n\geq2$, be a complete noncompact ancient Ricci flow. Assume that for every $t\in I$,
\[
    \mathcal R_{g(t)}\geq0,
    \qquad
    \sup_M|\operatorname{Rm}_{g(t)}|<\infty.
\]
where $\mathcal R$ is the curvature operator. Then
\[
    \operatorname{ASCR}(g(t))\in\{0,+\infty\}
    \qquad\text{for every }t\in I.
\]

Moreover, $\operatorname{ASCR}(g(t_0))=0$ for some $t_0\in I$ if and only if the flow is flat or, up to parabolic rescaling and time translation, is isometric to
\[
    \bigl(\mathbb R^{n-2}\times\mathbb R^2,\,
          g_{\mathrm E}+g_{\mathrm{cig}}(t)\bigr)/\Gamma,
    \qquad
    g_{\mathrm{cig}}(t)
    =\frac{dx^2+dy^2}{e^{4t}+x^2+y^2}.
\]
Here $\Gamma$ acts by isometries on each factor, and its action on $\mathbb R^{n-2}$ is free, properly discontinuous and cocompact.

In particular, if $n\geq3$ and there exists $(x_0,t_0)\in M\times I$ such that ${\rm Sec}_{g(t_0)}(x_0)>0$, then
$$\operatorname{ASCR}(g(t_0))=+\infty. $$
\end{theorem}

\begin{remark}
Theorem \ref{thm:main} gives an affirmative answer to Problem \ref{problem} of \cite{ascr-Book}. Under nonnegative curvature operator, strict positivity of sectional curvature at a single spacetime point suffices, without any Type~II or noncollapsing assumption. The dimension restriction is sharp, as shown by Hamilton's cigar soliton.
\end{remark}

In dimension four, Cho and Li \cite[Lemma~4.4]{ChoLi} proved that every complete ancient Ricci flow with uniformly positive isotropic
curvature has nonnegative curvature operator. Recently, Cao and Xie \cite[Theorem~1.1]{CX26} proved that every complete four-dimensional ancient Ricci flow with nonnegative isotropic curvature has nonnegative curvature operator. We therefore obtain the following immediate consequence.

\begin{corollary}
Let $(M^4,g(t))_{t\in I}$ be a complete noncompact ancient Ricci flow with nonnegative isotropic curvature and bounded curvature on each time slice. Then all the conclusions of Theorem~\ref{thm:main} hold.
\end{corollary}

\medskip

\noindent\textbf{Outline of the proof.}
The main difficulty is the possible collapse at infinity. We overcome this by combining the geometry of the asymptotic cone with a smooth local limit of the rescaled flows. A maximizing sequence for the weighted largest curvature eigenvalue, together with the second variation formula and holonomy theory, rules out finite asymptotic scalar curvature ratio in the positively curved case. For the general case, the soul and splitting theorems reduce the classification to a two-dimensional factor, which is identified with Hamilton's cigar soliton.

${}$

{\bf Declaration of AI}.
The authors considered this problem while teaching a graduate course in 2025. The solution emerged from subsequent discussions with GPT 6.2 Astra, although time constraints delayed its write-up. GPT-6.3 Astra assisted primarily with drafting and language editing. The authors take full responsibility for the mathematical content of this paper.

\section{ASCR can not be $0$ when the ${\rm Sec}>0$}
\label{ascr:reduction}
In this section, we give some estimates needed to rescale the flow at
infinity and show why it suffices to exclude finite positive ASCR.

After translating time, we take $t_0=0$ and restrict the flow to $t\leq0$. Unless otherwise indicated, all geometric quantities refer to $g=g(0)$. For $X,Y,Z\in TM$, we define the Riemannian curvature as
\[
    \operatorname{Rm}_g(X,Y)Z
    =\nabla_X\nabla_Y Z-\nabla_Y\nabla_X Z
    -\nabla_{[X,Y]}Z.
\]
The curvature operator $\mathcal R_g$ on $\Lambda^2 TM$
is defined by
\[
    \langle\mathcal R_g(X\wedge Y),Z\wedge W\rangle
    =\langle\operatorname{Rm}_g(X,Y)W,Z\rangle.
\]
For a two-plane $\sigma$ with orthonormal basis $X,Y$,
we write
\[
    {\rm Sec}_g(\sigma)={\rm Sec}_g(X,Y)
    =\langle\mathcal R_g(X\wedge Y),X\wedge Y\rangle.
\]
For any orthonormal frame $\{e_i\}_{i=1}^n$, the Ricci
tensor and scalar curvature are given by
\[
\begin{aligned}
    \operatorname{Ric}_g(X,Y)
    &=\sum_{i=1}^n
    \langle\operatorname{Rm}_g(e_i,X)Y,e_i\rangle,\\
    R_g&=\operatorname{tr}_g\operatorname{Ric}_g
    =2\operatorname{tr}\mathcal R_g.
\end{aligned}
\]

We first show that positivity of all sectional curvatures at one point extends to the entire time slice.
\begin{lemma}\label{ascr:propagate}
Let $(M^n,g(t))_{t\in(-\infty,0]}$ be a complete
ancient solution to the Ricci flow with nonnegative curvature operator,
that is,
\[
    \mathcal R_{g(t)}\geq 0
    \qquad\text{for all }t\in(-\infty,0].
\]
Suppose that there exists a point $p\in M$ such that
\[
    \operatorname{Sec}_{g(0)}(\sigma)>0
\]
for every two-dimensional subspace $\sigma\subset T_pM$.
Then $(M^n,g(0))$ has strictly positive sectional curvature everywhere.
More precisely,
\[
    \operatorname{Sec}_{g(0)}(\sigma)>0
\]
for every $x\in M$ and every two-dimensional subspace
$\sigma\subset T_xM$.
\end{lemma}

\begin{proof}
Apply Hamilton's strong maximum principle for the curvature operator
\cite[Theorem~A.7]{ascr-KL} on a time interval $[-T,0]$ with $T>0$.
At time zero the image of $\ascrR$ is a parallel subbundle. Since
$\ascrR$ is self-adjoint, its kernel is the orthogonal complement of
its image and is also parallel.

Suppose an orthonormal pair $X,Y\in T_xM$ spans a plane of zero curvature.
For a positive semidefinite self-adjoint map $B$, diagonalization gives
$$\langle Bu,u \rangle=0 \quad\Rightarrow\quad  Bu=0.$$ 
Applying this to $u=X\wedge Y$ gives $X\wedge Y\in\ker\ascrR_x$.  Since $M$ is connected, we can find a smooth curve $\gamma$ connecting $x$ to $p$. Let $P_{\gamma}$ be parallel transport along
$\gamma$. Then $P_{\gamma}X,P_{\gamma}Y$ are orthonormal and
$P_{\gamma}X\wedge P_{\gamma}Y\in\ker\ascrR_{p}$. The resulting zero-curvature plane at $p$ contradicts the assumption.
\end{proof}

Let $\lambda(x)$ be the largest eigenvalue of $\ascrR_x$ and put
\begin{equation}\label{ascr:A}
     A=\limsup_{x\to\infty}r(x)^2\lambda(x).
\end{equation}
The curvature operator has $\frac{n(n-1)}{2}$ nonnegative eigenvalues with sum
$\frac{R}{2}$. Consequently
\begin{equation}\label{ascr:compare}
   \lambda\le\frac R2\le\frac{n(n-1)}{2}\lambda,
   \qquad
   2A\le\ascrA(g)\le n(n-1)A .
\end{equation}
To control the rescaled flows at earlier times, we next derive the ancient Harnack inequality and the associated comparison estimates. The curvature bound is allowed to depend on time.
\begin{lemma}\label{lem:ancient-harnack}
Let $(M^n,g(t))_{t\in I}$ be a complete ancient Ricci flow
with nonnegative curvature operator and bounded curvature
at each time. Then, for every $(x,t)\in M\times I$ and
$V\in T_xM$, we have
\begin{equation}
\label{eq:ancient-harnack}
    \frac{\partial R}{\partial t}
    +2\langle\nabla R,V\rangle
    +2\operatorname{Ric}(V,V)\geq 0.
\end{equation}
Consequently, for any $t_1\leq t_2$ in $I$, we have
\begin{align}
    |\operatorname{Rm}|(x,t_1)
    &\leq R(x,t_1)\leq R(x,t_2),
    \label{eq:curvature-comparison}\\
    g(t_1)&\geq g(t_2),
    \label{eq:metric-comparison}\\
    d_{g(t_1)}(x,y)&\geq d_{g(t_2)}(x,y),
    \label{eq:distance-comparison}\\
    B_{g(t_1)}(x,\rho)
    &\subseteq B_{g(t_2)}(x,\rho)
    \label{eq:ball-comparison}
\end{align}
for all $x,y\in M$ and $\rho>0$.
\end{lemma}

\begin{proof}
Since the curvature operator is nonnegative, its eigenvalues
$\lambda_1,\ldots,\lambda_N$ are nonnegative, where
$N=\frac{n(n-1)}{2}$. Hence
\begin{equation}
\label{eq:curvature-norm}
    |\operatorname{Rm}|
    =2\left(\sum_{i=1}^{N}\lambda_i^2\right)^{1/2}
    \leq 2\sum_{i=1}^{N}\lambda_i
    =R
    \leq\sqrt{N}\,|\operatorname{Rm}|,
\end{equation}
where we prove the first inequality of \eqref{eq:curvature-comparison}.

We first show that the curvature is uniformly bounded on
every compact time interval, as required for the application
of Hamilton's differential Harnack inequality \cite{ascr-Ham}.
Fix a nondegenerate compact interval $J_0\subset I$ and set
\[
    Q(t)=\sup_{x\in M}R(x,t).
\]
By assumption, $Q$ is finite at every time. Moreover, $Q$
is lower semicontinuous, being the supremum of continuous
functions.

Let $F\subset J_0$ be the closed set of times at which $Q$
is unbounded in every relative neighborhood.
Suppose that $F$ is nonempty. Since
\[
    F=\bigcup_{j=1}^{\infty}
    \bigl(F\cap\{Q\leq j\}\bigr),
\]
the Baire category theorem yields a nondegenerate closed
interval $J=[c,d]\subset J_0$ whose relative interior in
$J_0$ intersects $F$, and a constant $B\geq 1$ such that
\[
    Q(t)\leq B
    \qquad
    \text{for all }t\in(F\cap J)\cup\{c,d\}.
\]

Let $(\alpha,\beta)$ be any connected component of
$(c,d)\setminus F$. By definition, the curvature is uniformly
bounded on every compact subinterval of $(\alpha,\beta)$.
For $\alpha<s<t<\tau<\beta$, Hamilton's trace Harnack
inequality \cite{ascr-Ham} with $V=0$ gives
\[
    \frac{\partial R}{\partial t}
    +\frac{R}{t-s}\geq 0.
\]
which implies
\[
    \frac{\partial}{\partial t}
    \bigl((t-s)R(x,t)\bigr)\geq 0.
\]
Integrating this inequality, we obtain
\[
    (t-s)R(x,t)\leq(\tau-s)R(x,\tau).
\]
For each fixed $x\in M$, letting $s\rightarrow\alpha$
and $\tau\rightarrow\beta$ yields
\[
    (t-\alpha)R(x,t)
    \leq(\beta-\alpha)R(x,\beta)
    \leq(\beta-\alpha)B.
\]
Therefore, by \eqref{eq:curvature-norm},
\[
    |\operatorname{Rm}|(x,t)
    \leq\frac{(\beta-\alpha)B}{t-\alpha},
    \qquad \alpha<t\leq\beta.
\]

Set $r_0=B^{-1/2}$ and $K_0=\max\{1,(d-c)B\}$.
Then
\[
    |\operatorname{Rm}|(x,\alpha)\leq r_0^{-2},
    \qquad
    |\operatorname{Rm}|(x,t)
    \leq\frac{K_0}{t-\alpha}.
\]
Since $\operatorname{Ric}\geq0$, the Ricci flow equation
implies that $g(t)$ is nonincreasing in time. Consequently,
\[
    B_{g(t)}(x,r_0)
    \subseteq B_{g(\beta)}(x,r_0)
\]
for every $t\in[\alpha,\beta]$. The latter ball is
relatively compact by completeness.
Applying Chen's local curvature estimate
\cite[Theorem~3.1]{ascr-Chen} at an arbitrary point
$x\in M$, we obtain
\[
    |\operatorname{Rm}|(x,t)
    \leq e^{C(n)K_0}r_0^{-2}
    =Be^{C(n)K_0}
\]
for every $t\in[\alpha,\beta]$.

This bound is independent of $x$ and of the connected
component $(\alpha,\beta)$. Together with the bound on
$(F\cap J)\cup\{c,d\}$ and \eqref{eq:curvature-norm},
it follows that $Q$ is uniformly bounded on $J$,
contradicting the choice of $J$.
Hence $F$ is empty. By compactness of $J_0$, a finite
covering argument gives
\begin{equation}
\label{eq:uniform-curvature-bound}
    \sup_{(x,t)\in M\times J_0}
    |\operatorname{Rm}|(x,t)<\infty.
\end{equation}

Fix $(x,t)\in M\times I$ and $V\in T_xM$.
By \eqref{eq:uniform-curvature-bound}, Hamilton's trace
Harnack inequality \cite{ascr-Ham} applies on every
compact time interval $[s,t]\subset I$, giving
\[
    \frac{\partial R}{\partial t}
    +\frac{R}{t-s}
    +2\langle\nabla R,V\rangle
    +2\operatorname{Ric}(V,V)\geq 0.
\]
Note that the solution is ancient, we may let $s\rightarrow-\infty$.
As $R(x,t)$ is fixed and finite, we have
\[
    \lim_{s\to-\infty}\frac{R(x,t)}{t-s}=0.
\]
It follows that
\[
    \frac{\partial R}{\partial t}
    +2\langle\nabla R,V\rangle
    +2\operatorname{Ric}(V,V)\geq 0,
\]
which proves \eqref{eq:ancient-harnack}.

Taking $V=0$, we obtain
\[
    \frac{\partial R}{\partial t}\geq 0.
\]
Combining this with \eqref{eq:curvature-norm} yields
\[
    |\operatorname{Rm}|(x,t_1)
    \leq R(x,t_1)\leq R(x,t_2)
\]
whenever $t_1\leq t_2$, proving \eqref{eq:curvature-comparison}.

The assumption of the curvature operator implies $\operatorname{Ric}\geq 0$. Therefore,
\[
    g(t_2)-g(t_1)
    =-2\int_{t_1}^{t_2}
    \operatorname{Ric}_{g(s)}\,ds
    \leq 0.
\]
This proves \eqref{eq:metric-comparison}.

For any piecewise smooth curve
$\gamma:[0,1]\to M$, we consequently have
\begin{align}
    L_{g(t_1)}(\gamma)= \int_0^1\sqrt{g(t_1)(\dot{\gamma},\dot{\gamma})}\,ds\geq
    \int_0^1\sqrt{g(t_2)(\dot{\gamma},\dot{\gamma})}\,ds=L_{g(t_2)}(\gamma).\notag
\end{align}
Taking the infimum over all such curves joining $x$ and $y$
gives
\[
    d_{g(t_1)}(x,y)\geq d_{g(t_2)}(x,y),
\]
which immediately implies
\[
    B_{g(t_1)}(x,\rho)
    \subseteq B_{g(t_2)}(x,\rho).
\]
This completes the proof.
\end{proof}
We now rule out vanishing ASCR in dimensions $n\geq3$. This step uses only the geometry of a single time slice.
\begin{theorem}\label{thm:positive-ascr}
Let $(M^n,g)$, $n\geq 3$, be a complete noncompact
Riemannian manifold with nonnegative sectional curvature.
Suppose that there exists a point $p_0\in M$ such that
\[
    \operatorname{Sec}_g(\sigma)>0
\]
for every two-dimensional plane $\sigma\subset T_{p_0}M$.
Then
\[
    \operatorname{ASCR}(g)>0.
\]
\end{theorem}

\begin{proof}
Fix a basepoint $p\in M$ and write $r(x)=d_g(p,x).$
We prove this theorem by contradiction. Suppose that
\begin{equation}
\label{eq:vanishing-ascr}
    \operatorname{ASCR}(g)
    =\limsup_{x\to\infty}r(x)^2R(x)=0.
\end{equation}
For each $x\in M$, define
\[
    K_{\max}(x)
    =\max_{\substack{\sigma\subset T_xM\\
                      \dim\sigma=2}}
      |\operatorname{Sec}_g(\sigma)|.
\]
Since the sectional curvature is nonnegative, for any
orthonormal basis $\{e_1,\ldots,e_n\}$ of $T_xM$, we have
\[
    R(x)
    =2\sum_{1\leq i<j\leq n}
    \operatorname{Sec}_g(e_i,e_j).
\]
Choosing $e_1$ and $e_2$ to span a plane realizing
$K_{\max}(x)$, we obtain
\[
    0\leq K_{\max}(x)\leq\frac{R(x)}{2}.
\]
Multiplying by $r(x)^2$ and using
\eqref{eq:vanishing-ascr}, we conclude that
\begin{equation}
\label{eq:asymptotic-flatness}
    0\leq
    \limsup_{x\to\infty}r(x)^2K_{\max}(x)
    \leq\frac12\operatorname{ASCR}(g)=0.
\end{equation}
By the rigidity theorem of Petrunin and Tuschmann \cite[Theorem~B]{ascr-PT}, the universal Riemannian covering $(\widetilde M,\widetilde g)$ splits isometrically as
\begin{equation}
\label{eq:pt-splitting}
    (\widetilde M,\widetilde g)
    \cong
    (\mathbb R^{n-2},g_{\mathrm{Euc}})
    \times(\Sigma^2,h),
\end{equation}
where $(\Sigma^2,h)$ is a complete asymptotically flat
Riemannian surface.

Let
\[
    \pi:(\widetilde M,\widetilde g)\longrightarrow(M,g)
\]
be the covering map, and choose a lift $\widetilde p_0\in\pi^{-1}(p_0)$. Since $n\geq 3$, the Euclidean factor in
\eqref{eq:pt-splitting} has positive dimension.
Choose unit vectors
\[
    X\in T_v\mathbb R^{n-2},
    \qquad
    Y\in T_q\Sigma,
\]
where $\widetilde p_0=(v,q)$.

By the curvature formula for Riemannian products,
every mixed two-plane has zero sectional curvature.
In particular,  $\operatorname{Sec}_{\widetilde g}(X,Y)=0.$
Since $\pi$ is a local isometry, it preserves sectional
curvature. Consequently,
\[
    \operatorname{Sec}_g
    \bigl(d\pi_{\widetilde p_0}X,
          d\pi_{\widetilde p_0}Y\bigr)
    =\operatorname{Sec}_{\widetilde g}(X,Y)
    =0.
\]
This contradicts the strict positivity of the sectional
curvature at $p_0$.
%
\end{proof}




\section{The Link of the Asymptotic Cone}
\label{sec:asymptotic-cone}
In this section, we study the geometry of the asymptotic cone. Our main goal is to show that its unit link is connected and contains at least two points. This will allow us to construct transverse directions in the subsequent argument.

Fix a complete noncompact time slice $g=g(0)$ and $p\in M$.
Write $r(x)=d_g(p,x)$. We assume that ${\rm Sec}_g>0$ and
$0<\operatorname{ASCR}(g)<\infty$. Finiteness gives
\begin{equation}\label{eq:quadratic-decay}
    0<K_g(\sigma)\leq \frac12 R(x)
    \leq \frac{C}{1+r(x)^2}
    \qquad (\sigma\subset T_xM).
\end{equation}
Indeed, $R$ is twice the sum of the sectional curvatures
of the coordinate planes in any orthonormal basis.

By the asymptotic cone theorem for nonnegative sectional curvature \cite[p.~776]{ascr-PT}, for any $s_i\to\infty$ we have
pointed Gromov--Hausdorff convergence
\begin{equation}\label{eq:asymptotic-cone}
    (M,s_i^{-2}g,p)\longrightarrow (C(Z),o).
\end{equation}
Here $o$ is the vertex and $Z=\{z\in C(Z)\ |\ d_C(o,z)=1\}$ is the compact
unit link. In terms of the angular distance $d_Z\in[0,\pi]$,
the cone metric satisfies
\begin{equation}\label{eq:cone-cosine-law}
    d_C((u,\eta),(v,\zeta))^2
    =u^2+v^2-2uv\cos d_Z(\eta,\zeta).
\end{equation}
where $(u,\eta),(v,\zeta)\in C(Z)$.

\begin{prop}\label{thm:nontrivial-link}
Let $(M^n,g)$, $n\geq3$, be a complete noncompact Riemannian manifold
with ${\rm Sec}_g>0$ and finite $\operatorname{ASCR}(g)$.
Then $Z$ is connected and contains at least two points.
In particular, for every $\eta\in Z$ and $\varepsilon>0$,
there exists $\zeta\in Z$ with
$$0<d_Z(\eta,\zeta)<\varepsilon.$$
\end{prop}

\begin{proof}
We first show that $Z$ is connected by constructing smooth spheres whose rescalings converge to an entire sphere in $C(Z)$. 
For each unit-speed ray $\gamma$ emanating from $p$,
define
\[
    b_\gamma(x)
    =\lim_{T\to\infty}
    \bigl(T-d_g(x,\gamma(T))\bigr),
    \qquad
    b(x)=\sup_\gamma b_\gamma(x).
\]
Since ${\rm Sec}_g>0$, the Busemann function $b$ is
convex, proper and $1$-Lipschitz.
Moreover, by Chow--Lu
\cite[Lemmas~6 and~7]{ascr-CL}, there exists a function
$\theta(s)\to0$ as $s\to\infty$ such that
\[
    (1-\theta(r(x)))r(x)\leq b(x)\leq r(x).
\]
Consequently,
\begin{equation}\label{eq:busemann-asymptotic}
    \sup_{r(x)=s}\frac{|b(x)-s|}{s}
    \longrightarrow0
    \qquad\text{as }s\to\infty.
\end{equation}
By Greene--Wu \cite[Theorems~1(a) and~2(a)]{ascr-GW}, there is
a smooth strictly convex exhaustion $H\geq0$. For each large
$s$, choose $\delta_s>0$ with
$$\delta_s\max_{\overline B_g(p,s)}H\leq\frac{1}{4}.$$
Since $b$ is convex, the function $b+\delta_sH$ is strictly
convex. By the approximation theorem of Greene--Wu
\cite[Theorem~2(a)]{ascr-GW}, there exists a smooth strictly
convex function $F_s$ satisfying
\[
    |F_s-(b+\delta_sH)|<\frac14
    \qquad\text{on }M.
\]
Consequently, using $H\geq0$ and $b\leq r$, we obtain
\[
    F_s\geq b-\frac14\quad\text{on }M,
    \qquad
    F_s\leq r+\frac12\quad\text{on }B_g(p,s).
\]

Set $\Omega_s=\{x\in M:F_s(x)\leq s\}$. By the preceding
estimates and \eqref{eq:busemann-asymptotic}, we have
\begin{equation}\label{eq:convex-domain-inclusions}
    B_g(p,s-1)\subset\Omega_s
    \subset\left\{b\leq s+\frac14\right\}
    \subset B_g(p,s+o(s)).
\end{equation}
Thus $\Omega_s$ is compact by completeness. Moreover,
the convexity of $F_s$ along geodesics implies that
$\Omega_s$ is totally convex.

Since $F_s$ is an exhaustion function with positive definite
Hessian, it has a unique nondegenerate minimum and no other
critical points. By the Morse lemma, its level sets near
the minimum are diffeomorphic to $S^{n-1}$. The absence
of other critical points allows us to identify these
level sets with $\partial\Omega_s$ via the gradient flow
of $F_s$. Consequently,
\[
    \partial\Omega_s\cong S^{n-1}.
\]

By \eqref{eq:quadratic-decay} and
\eqref{eq:convex-domain-inclusions}, there exists a constant
$D>0$, independent of $s$, such that
\[
    0<{\rm Sec}_g\leq\frac{D^2}{s^2}
    \qquad\text{on }M\setminus\Omega_s.
\]
Set
\[
    \kappa_s=\frac{D}{s},\qquad
    \rho_s=\frac{\pi}{4\kappa_s},\qquad
    u_s(x)=d_g(x,\Omega_s),
\]
and consider the parallel hypersurface
\[
    \Sigma_s=\{x\in M:u_s(x)=\rho_s\}.
\]
Since $\Omega_s$ is compact and totally convex with smooth
strictly convex boundary, the parallel hypersurface estimates
of Chow--Lu \cite[Lemma~16]{ascr-CL} apply.
In particular, the outward normal exponential map
\[
    \Phi_s:\partial\Omega_s\times(0,2\rho_s)
    \longrightarrow\{0<u_s<2\rho_s\},
    \qquad
    \Phi_s(y,u)=\exp_y(u\nu_s(y)),
\]
is a diffeomorphism, where $\nu_s$ denotes the outward unit normal to $\partial\Omega_s$. Consequently, $\Sigma_s$ is a smooth embedded hypersurface satisfying
\[
    \Sigma_s\cong\partial\Omega_s\cong S^{n-1}.
\]
In the outward normal coordinates introduced above, write
\[
    g=du^2+g_{s,u},
\]
where $g_{s,u}$ denotes the induced metric on the parallel
hypersurface $\{u_s=u\}$. By Chow--Lu
\cite[Lemma~16(ii)]{ascr-CL}, its second fundamental form
with respect to the outward unit normal satisfies
\begin{equation}\label{eq:parallel-comparison}
    -\kappa_s\tan(\kappa_su)\,g_{s,u}
    \leq \mathrm{II}_{s,u}
    =\frac12\partial_u g_{s,u}
    \leq\frac1u g_{s,u}.
\end{equation}
Since $\kappa_s\rho_s=\frac{\pi}{4}$, for
$\frac{\rho_s}{2}\leq u\leq\frac{3\rho_s}{2}$ we have
\[
    \frac{\pi}{8}\leq\kappa_su\leq\frac{3\pi}{8},
    \qquad
    \frac1u\leq\frac{8\kappa_s}{\pi}.
\]
It follows from \eqref{eq:parallel-comparison} and
$\kappa_s=\frac{D}{s}$ that
\begin{equation}\label{eq:collar-estimate}
    |\mathrm{II}_{s,u}|\leq\frac{C_1}{s},
    \qquad
    \left(\frac{\rho_s}{2}\leq u
    \leq\frac{3\rho_s}{2}\right),
\end{equation}
where $C_1>0$ is independent of $s$.

For orthonormal tangent vectors $X,Y$ to $\Sigma_s$,
the Gauss equation gives
$$ {\rm Sec}_{\Sigma_s}(X,Y)={\rm Sec}_g(X,Y)+\mathrm{II}(X,X)\mathrm{II}(Y,Y)-\mathrm{II}(X,Y)^2.$$
Using the ambient curvature bound and
\eqref{eq:collar-estimate}, we obtain
\begin{equation}\label{eq:parallel-sphere-curvature}
    \sup_{\Sigma_s}|{\rm Sec}_{\Sigma_s}|\leq \frac{C_2}{s^2}.
\end{equation}

By \eqref{eq:convex-domain-inclusions}, there exists
$e_s\geq0$ with $e_s=o(s)$ such that
\[
    B_g(p,s-1)\subset\Omega_s\subset B_g(p,s+e_s).
\]
Since $d_g(x,B_g(p,R))=(r(x)-R)_+$, where
$a_+=\max\{a,0\}$, we obtain
\begin{equation}\label{eq:distance-comparison1}
    (r(x)-s-e_s)_+
    \leq u_s(x)
    \leq(r(x)-s+1)_+.
\end{equation}
In particular, for every $x\in\Sigma_s$, we have
$u_s(x)=\rho_s$ and hence
\[
    s+\rho_s-1\leq r(x)\leq s+\rho_s+e_s.
\]
Recalling that $\frac{\rho_s}{s}=\frac{\pi}{4D}$, this gives
\[
    \sup_{x\in\Sigma_s}
    \left|\frac{r(x)}s-r_\ast\right|\longrightarrow0,
    \qquad r_\ast=1+\frac{\pi}{4D}.
\]
Consequently, every limit point of the rescaled hypersurfaces $\Sigma_{s_i}$ under \eqref{eq:asymptotic-cone} lies in $S_{C(Z)}(o,r_\ast)$.

Conversely, let $z\in S_\ast:=S_{C(Z)}(o,r_\ast)$ and choose $x_i\in M$ converging to $z$ under the pointed Gromov--Hausdorff convergence \eqref{eq:asymptotic-cone}. Then
\[
    \frac{r(x_i)}{s_i}\longrightarrow r_\ast,
\]
and hence, by \eqref{eq:distance-comparison1}, $u_{s_i}(x_i)=\rho_{s_i}+o(s_i).$
Since $\frac{\rho_{s_i}}{s_i}=\frac{\pi}{4D}$, we have
$\frac{u_{s_i}(x_i)}{\rho_{s_i}}\to1$. Thus, for sufficiently
large $i$, $x_i$ lies in the normal collar. Projecting
$x_i$ along the normal geodesic onto $\Sigma_{s_i}$,
we obtain $y_i\in\Sigma_{s_i}$ satisfying
\[
    d_g(x_i,y_i)
    \leq |u_{s_i}(x_i)-\rho_{s_i}|
    =o(s_i).
\]
Consequently, $d_{s_i^{-2}g}(x_i,y_i)\longrightarrow0,$ which implies $y_i\to z$.

We now realize the pointed convergence on a sufficiently
large closed ball in a common compact metric space $(W,d)$.
Let $A_i$ denote the image of $\Sigma_{s_i}$ endowed with
the rescaled ambient distance. The preceding radial estimate
and compactness imply
\[
    \sup_{x\in A_i}d(x,S_\ast)\longrightarrow0.
\]
On the other hand, the normal projection argument gives
$d(z,A_i)\to0$ for every $z\in S_\ast$. Since the functions
$d(\cdot,A_i)$ are uniformly $1$-Lipschitz and $S_\ast$
is compact, the convergence is uniform. Hence
\[
    \sup_{z\in S_\ast}d(z,A_i)\longrightarrow0.
\]
We conclude that
\[
    d_H(A_i,S_\ast)\longrightarrow0.
\]
Since $A_i$ is homeomorphic to $S^{n-1}$, it is connected. We claim that $S_\ast$ is connected as well. Otherwise, write
\[
    S_\ast=E_1\cup E_2,
\]
where $E_1$ and $E_2$ are disjoint nonempty compact sets.
Set $\varepsilon=\frac{d(E_1,E_2)}{3}>0$ and let $U_j$ be the
$\varepsilon$-neighborhood of $E_j$, $j=1,2$. Then $U_1\cap U_2=\emptyset$.

By Hausdorff convergence, for all sufficiently large $i$,
\[
    A_i\subset U_1\cup U_2,
    \qquad
    A_i\cap U_j\neq\emptyset,\quad j=1,2,
\]
contradicting the connectedness of $A_i$.
Hence $S_\ast$ is connected. Since the radial map
\[
    Z\longrightarrow S_\ast,
    \qquad \eta\longmapsto(r_\ast,\eta),
\]
is a homeomorphism, $Z$ is connected.

Next, we prove that $Z$ contains at least two points. Suppose that $Z$ consists of a single point. Then $C(Z)$ is a ray and $S_\ast$ is a singleton. By Hausdorff convergence,
\[
    \frac{\operatorname{diam}_M(\Sigma_{s_i})}{s_i}
    =\operatorname{diam}(A_i)
    \leq 2d_H(A_i,S_*)\longrightarrow0.
\]
Writing $s=s_i$ for simplicity, we obtain
\[
    d_s:=\operatorname{diam}_M(\Sigma_s)=o(s).
\]
To apply the almost flat manifold theorem, we need to
establish the same estimate for the intrinsic diameter
of $\Sigma_s$.

For any $x,y\in\Sigma_s$, let
$\gamma:[0,\ell]\to M$ be a unit-speed minimizing
geodesic joining $x$ to $y$, where
$\ell=d_g(x,y)\leq d_s$.
Since $u_s$ is $1$-Lipschitz and $u_s(x)=\rho_s$,
\[
    |u_s(\gamma(t))-\rho_s|
    \leq d_g(\gamma(t),x)
    \leq\ell\leq d_s.
\]
As $\rho_s=\frac{\pi s}{4D}$ and $d_s=o(s)$, we have
$\frac{d_s}{\rho_s}\to0$. Consequently, for all sufficiently
large $s$,
\[
    \frac{\rho_s}{2}\leq u_s(\gamma(t))
    \leq\frac{3\rho_s}{2},
    \qquad t\in[0,\ell].
\]
Thus $\gamma$ lies entirely in the normal collar where
\eqref{eq:collar-estimate} holds.

Let $P_s(u,z)=(\rho_s,z)$ denote the normal projection
onto $\Sigma_s$. For any nonzero tangential vector $\xi$
with fixed components in the normal coordinates,
\eqref{eq:parallel-comparison} and
\eqref{eq:collar-estimate} imply
\[
    \left|\partial_u\log|\xi|_{g_{s,u}}\right|
    =\frac{|\mathrm{II}_{s,u}(\xi,\xi)|}
           {g_{s,u}(\xi,\xi)}
    \leq\frac{C_1}{s}.
\]
Integrating from $u$ to $\rho_s$ gives
\[
    |\xi|_{g_{s,\rho_s}}\leq
    e^{C_1|u-\rho_s|/s}|\xi|_{g_{s,u}}.
\]

Writing $\dot\gamma=a\partial_u+\xi$ and using
$|u_s(\gamma(t))-\rho_s|\leq d_s$, we have
\begin{align}
    |dP_s(\dot\gamma)|_{g_{s,\rho_s}}=|\xi|_{g_{s,\rho_s}}\leq e^{C_1d_s/s}|\xi|_{g_{s,u}}\leq e^{C_1d_s/s}|\dot\gamma|_g.\notag
\end{align}
Since $P_s\circ\gamma$ joins $x$ and $y$ in $\Sigma_s$,
it follows that
\[
    d_{\Sigma_s}(x,y)
    \leq L_{\Sigma_s}(P_s\circ\gamma)
    \leq e^{C_1d_s/s}d_g(x,y).
\]
Taking the supremum over $x,y\in\Sigma_s$ and recalling
that $d_s=o(s)$, we conclude that
\[
    \operatorname{diam}_{\Sigma_s}(\Sigma_s)
    \leq e^{C_1d_s/s}d_s=o(s).
\]
Combining this with \eqref{eq:parallel-sphere-curvature},
we obtain
\[
    \sup_{\Sigma_s}|{\rm Sec}_{\Sigma_s}|\,
    \operatorname{diam}_{\Sigma_s}(\Sigma_s)^2
    \leq C_2
    \left(
        \frac{\operatorname{diam}_{\Sigma_s}(\Sigma_s)}{s}
    \right)^2
    \longrightarrow0.
\]
By the Gromov-Ruh almost flat manifold theorem
\cite{ascr-Ruh}, the universal cover of $\Sigma_s$
is therefore diffeomorphic to $\mathbb R^{n-1}$
for all sufficiently large $s=s_i$.
However, $\Sigma_s$ is diffeomorphic to $S^{n-1}$
and hence is simply connected since $n\geq3$.
Its universal cover is thus compact, a contradiction.
Consequently, $Z$ contains at least two points.

Finally, since $Z$ is connected and contains at least
two points, it has no isolated points. This proves
the proposition.
\end{proof}

\section{From a Maximizing Sequence to a Smooth Local Limit}
\label{sec:local-limit}
In this section, we rescale the Ricci flow along a maximizing sequence for $r^2\lambda$ and construct a smooth local limit, even in the presence of collapse. We then relate this limit to the asymptotic cone through a $1$-Lipschitz map and show that the weighted curvature
function attains its maximum $A$ at the basepoint.

By the definition of $A$ in \eqref{ascr:A}, there exists a sequence
$x_i\to\infty$ such that
\begin{equation}\label{eq:maximizing-sequence}
    r_i:=r(x_i)\to\infty,
    \qquad
    r_i^2\lambda(x_i)\to A.
\end{equation}
Consider the parabolically rescaled Ricci flows
\begin{equation}\label{eq:scale}
    g_i(t)=r_i^{-2}g(r_i^2t)
\end{equation}
and the associated distance functions
\[
    f_i(x)=d_{g_i(0)}(p,x)=\frac{r(x)}{r_i}.
\]
By the scaling properties of distance and curvature,
\[
    f_i(x_i)=1,\qquad
    \lambda_{g_i(0)}(x_i)
    =r_i^2\lambda(x_i)\longrightarrow A.
\]

Since $d_{g_i(0)}(p,x_i)=1$, the pointed
Gromov--Hausdorff convergence
\eqref{eq:asymptotic-cone} implies, after passing to
a subsequence, that
\begin{equation}\label{eq:marked-convergence}
    (M,g_i(0),p,x_i)
    \longrightarrow(C(Z),d_C,o,y),
\end{equation}
where $d_C(o,y)=1$. Thus $y=(1,\eta)$ for some $\eta\in Z$.

The following lemma provides a smooth local limit of the rescaled flows while preserving the curvature information at the maximizing points, even in the presence of collapse.
\begin{lemma}\label{lem:smooth-chart}
Let $(M^n,g(t))_{t\in I}$ be a complete noncompact ancient Ricci flow with nonnegative curvature operator and bounded curvature on compact time intervals. Suppose that
\[
    0<\operatorname{ASCR}(g(0))<\infty.
\]
Let $x_i$ and $g_i(t)$ be as in
\eqref{eq:maximizing-sequence} and \eqref{eq:scale},
respectively. Then there exist a constant $a>0$ and time-independent local diffeomorphisms
\[
    \Phi_i:U:=B_{\mathbb R^n}(0,a)\longrightarrow M,
    \qquad \Phi_i(q)=x_i,
\]
where $q=0$, such that, after passing to a subsequence,
\[
    h_i(t):=\Phi_i^*g_i(t)\longrightarrow h(t)
    \qquad\text{in }C^\infty_{\mathrm{loc}}
    (U\times[-1,0]).
\]
Moreover, $h(t)$ is a smooth Ricci flow with nonnegative
curvature operator satisfying
\[
    \lambda_{h(0)}(q)=A>0.
\]
\end{lemma}
\begin{proof}
For $t\leq0$, we get $g_i(t)\geq g_i(0)$ from \eqref{eq:metric-comparison}. For $x\ne p$, \eqref{eq:curvature-comparison} and quadratic decay at time zero give
\begin{align}
    |\operatorname{Rm}_{g_i(t)}|(x) \leq r_i^2R(x,r_i^2t)\leq r_i^2R(x,0)
    \leq\frac{Cr_i^2}{1+r(x)^2}\leq\frac{C}{f_i(x)^2}.
    \label{eq:rescaled-bound}
\end{align}
On $B_{g_i(0)}(x_i,\frac{1}{2})$, the triangle inequality gives
$$f_i(x)\geq f_i(x_i)-d_{g_i(0)}(x_i,x)\geq\frac12,$$
which implies
$$|\operatorname{Rm}_{g_i(t)}|\leq4C$$
on $B_{g_i(0)}(x_i,\frac{1}{2})\times[-2,0]$.

For every $x\in B_{g_i(0)}(x_i,\frac{1}{4})$, metric comparison gives
\[
    \overline B_{g_i(-2)}(x,1/8)
    \subseteq\overline B_{g_i(0)}(x,1/8)
    \subset B_{g_i(0)}(x_i,1/2).
\]
Applying Shi's local derivative estimates \cite[Theorem~D.1]{ascr-KL} with initial time $-2$ and radius $\frac{1}{8}$ at each such point $x$, we obtain
\begin{equation}\label{eq:local-shi}
    \sup_{B_{g_i(0)}(x_i,\frac{1}{4})\times[-1,0]}
    |\nabla^m\operatorname{Rm}_{g_i(t)}|
    \leq C_m,
    \qquad m=0,1,\ldots,
\end{equation}
where the constants $C_m$ are independent of $i$.

To overcome the possible degeneration of the injectivity
radius, we work in fixed exponential coordinates.
Choose a linear isometry
\[
    E_i:(\mathbb R^n,g_{\mathrm{Euc}})
    \longrightarrow(T_{x_i}M,g_i(0))
\]
and define
\[
    \Phi_i(v)=\exp_{x_i}^{g_i(0)}(E_iv),
    \qquad v\in B(0,2a).
\]
Since
\[
    d_{g_i(0)}(x_i,\Phi_i(v))\leq |v|,
\]
we have
\[
    \Phi_i(B(0,2a))
    \subset B_{g_i(0)}(x_i,\frac{1}{4})
\]
whenever $2a<\frac{1}{4}$.
By the uniform sectional curvature bound and the Rauch comparison theorem, we may choose $a>0$ independently of $i$ such that $2a<\frac{1}{4}$, the differential $d\Phi_i$ is nonsingular throughout $B(0,2a)$, and
\begin{equation}\label{eq:metric-equivalence}
    c\,g_{\mathrm{Euc}}
    \leq\Phi_i^*g_i(0)
    \leq C'\,g_{\mathrm{Euc}},
\end{equation}
where $c,C'>0$ are independent of $i$.

Although $\Phi_i$ need not be injective, it is a local
diffeomorphism. We may therefore define the pullback
metrics
\[
    h_i(t)=\Phi_i^*g_i(t),
    \qquad -1\leq t\leq0.
\]
Since $\Phi_i$ is independent of time, the naturality of the Ricci tensor gives
\begin{align}
    \frac{\partial h_i(t)}{\partial t}=\Phi_i^*\left(\frac{\partial g_i(t)}{\partial t}\right)=-2\Phi_i^*\operatorname{Ric}_{g_i(t)}=-2\operatorname{Ric}_{h_i(t)}.\notag
\end{align}
Thus $(B(0,2a),h_i(t))_{t\in[-1,0]}$ is a sequence of smooth Ricci flows.

We first observe that the Euclidean coordinates on
$B(0,2a)$ are normal coordinates for $h_i(0)$ centered
at $q=0$. Indeed, for any $v\in B(0,2a)$, the radial
segment $\alpha(s)=sv$, $s\in[0,1]$, satisfies
\[
    \Phi_i(\alpha(s))
    =\exp_{x_i}^{g_i(0)}(sE_iv).
\]
Since $\Phi_i$ is a local isometry with respect to
$h_i(0)$ and $g_i(0)$, $\alpha$ is an $h_i(0)$-geodesic
with initial velocity $v$. Hence
\[
    \exp_q^{h_i(0)}(v)=v,
    \qquad |v|<2a.
\]
Thus the pullback metrics admit normal coordinates
of uniform radius, even if the injectivity radii of
$(M,g_i(0))$ at $x_i$ tend to zero.

For every fixed nonzero tangent vector $W$, the curvature bound and the Ricci flow equation give
\[
   \left|
   \frac{\partial}{\partial t}
   \log h_i(t)(W,W)
   \right|
   =2\frac{|\operatorname{Ric}_{h_i(t)}(W,W)|}
          {h_i(t)(W,W)}
   \leq C_0.
\]
Integrating in time and using \eqref{eq:metric-equivalence}, we obtain
\[
   c_1g_{\mathrm{Euc}}
   \leq h_i(t)\leq c_2g_{\mathrm{Euc}},
   \qquad -1\leq t\leq0,
\]
where $c_1,c_2>0$ are independent of $i$.

We now apply Hamilton's coordinate estimates \cite[Lemma~17]{Glick} with the Euclidean background metric. Indeed, the spatial derivatives of $h_i(0)$ are uniformly bounded by the normal-coordinate estimates above, while \eqref{eq:local-shi} provides uniform bounds for all covariant derivatives of the curvature throughout $[-1,0]$. Hence, for every compact set $K\subset U$ and every multi-index $\alpha$,
\[
   \sup_{K\times[-1,0]}
   |\partial^\alpha h_i(t)|_{g_{\mathrm{Euc}}}
   \leq C_{K,\alpha}.
\]
Since the Ricci tensor is a smooth expression in the
metric, its inverse and its first two spatial derivatives,
successive differentiation of the Ricci flow equation
yields
\begin{equation}\label{eq:mixed-derivatives}
   \sup_{K\times[-1,0]}
   |\partial_t^\ell\partial^\alpha h_i(t)|_{g_{\mathrm{Euc}}}
   \leq C_{K,\alpha,\ell},
   \qquad \ell=0,1,\ldots,
\end{equation}
with constants independent of $i$.

By the Arzel\`a--Ascoli theorem and a diagonal argument,
after passing to a subsequence, we obtain
\[
    h_i(t)\longrightarrow h(t)
    \qquad\text{in }
    C^\infty_{\mathrm{loc}}(U\times[-1,0]).
\]
The Ricci flow equation and nonnegativity of the curvature
operator pass to the limit. Finally, by continuity of the
largest eigenvalue,
\begin{align}
    \lambda_{h(0)}(q)=\lim_{i\to\infty}\lambda_{h_i(0)}(q)=\lim_{i\to\infty}r_i^2\lambda(x_i)=A.\notag
\end{align}
This completes the proof.
\end{proof}
We now relate the smooth local limit obtained above to the asymptotic cone. This allows us to transfer the metric information of the cone to the smooth limit, where curvature and variational arguments are available.
Write $h=h(0)$ and let $d_h$ denote the intrinsic distance on $U$, computed using curves contained in $U$.

\begin{lemma}\label{lem:chart}
Under the assumptions of Lemma \ref{lem:smooth-chart}. There exists a $1$-Lipschitz map
\[
    \pi:(U,d_h)\longrightarrow(C(Z),d_C)
\]
with $\pi(q)=y$.
If $f(v)=d_C(o,\pi(v)),$ then
\begin{equation}\label{eq:max}
    f^2\lambda_h\leq A
    \quad\text{on }U,
    \qquad
    f(q)=1,
    \qquad
    \lambda_h(q)=A.
\end{equation}
Moreover, for each $z\in C(Z)$ with $0<L:=d_C(y,z)<\frac{a}{2}$, there exists a unit-speed $h$-geodesic
\[
    \gamma:[0,L]\longrightarrow U
\]
starting at $q$ such that $\pi\circ\gamma$ is a unit-speed minimizing segment from $y$ to $z$.
\end{lemma}
\begin{proof}
Recall that the marked convergence \eqref{eq:marked-convergence} on closed balls of radius $2$ in a common compact metric space $(X,d_X)$,
suppressing the isometric embeddings from the notation.
For every $v\in\overline U$, the radial geodesic from $x_i$ to $\Phi_i(v)$ has length $|v|$. Hence
\[
   d_{g_i(0)}(p,\Phi_i(v))
   \leq d_{g_i(0)}(p,x_i)
       +d_{g_i(0)}(x_i,\Phi_i(v))
   \leq 1+|v|<2.
\]
Thus the images of $\overline U$ lie in these balls.

For any $v,w\in\overline U$, the straight segment
$[v,w]$ lies in $\overline U$. By
\eqref{eq:metric-equivalence},
\[
\begin{aligned}
   d_X(\Phi_i(v),\Phi_i(w))
   &\leq L_{g_i(0)}(\Phi_i\circ[v,w])\\
   &=L_{h_i(0)}([v,w])\\
   &\leq C_0|v-w|,
\end{aligned}
\]
where $C_0$ is independent of $i$.

The Arzel\`a--Ascoli theorem therefore gives a
subsequence converging uniformly on $\overline U$.
By Hausdorff convergence, the limiting map takes
values in $C(Z)$. Denote its restriction to $U$ by
\[
   \pi:U\longrightarrow C(Z).
\]
Since $\Phi_i(q)=x_i\to y$, we have $\pi(q)=y$.

To prove that $\pi$ is $1$-Lipschitz, let $\sigma$
be any piecewise smooth curve in $U$ joining $v$ to $w$.
The smooth convergence $h_i(0)\to h$ gives
\[
\begin{aligned}
   d_C(\pi(v),\pi(w))
   &=\lim_{i\to\infty}
     d_{g_i(0)}(\Phi_i(v),\Phi_i(w))\\
   &\leq\lim_{i\to\infty}L_{h_i(0)}(\sigma)\\
   &=L_h(\sigma).
\end{aligned}
\]
Taking the infimum over all such curves yields
\begin{align}\label{eq:projection}
    d_C(\pi(v),\pi(w))\leq d_h(v,w).
\end{align}
   
By the triangle inequality,
\[
   |f(v)-f(w)|
   \leq d_C(\pi(v),\pi(w))
   \leq d_h(v,w).
\]
Thus $f$ is $1$-Lipschitz.

Moreover, the convergence of the basepoints and
the locally uniform convergence $\Phi_i\to\pi$ imply
\[
   f_i\circ\Phi_i\longrightarrow f
   \qquad\text{locally uniformly on }U.
\]
In particular,
\[
   f(q)=d_C(o,y)=1.
\]

We next establish the weighted curvature bound.
Since $g_i(0)=r_i^{-2}g$, the triangle inequality gives
\[
\begin{aligned}
   r(\Phi_i(v))
   &\geq r_i-d_g(x_i,\Phi_i(v))\\
   &\geq r_i(1-|v|)\\
   &\geq (1-a)r_i\longrightarrow\infty
\end{aligned}
\]
uniformly for $v\in U$.

Under the rescaling \eqref{eq:scale}, the eigenvalues
of the curvature operator are multiplied by $r_i^2$.
Since $h_i(0)=\Phi_i^*g_i(0)$, we have
\[
   \lambda_{h_i(0)}(v)
   =r_i^2\lambda(\Phi_i(v)).
\]
Together with the definition of $f_i$, this yields
\begin{equation}\label{eq:weighted-identity}
   (f_i\circ\Phi_i)^2\lambda_{h_i(0)}
   =(r^2\lambda)\circ\Phi_i.
\end{equation}
The smooth convergence $h_i(0)\to h$ implies that $\lambda_{h_i(0)}\to\lambda_h$ locally uniformly, by continuity of the largest eigenvalue of a self-adjoint operator. Hence, for every $v\in U$,
\[
\begin{aligned}
   f(v)^2\lambda_h(v)
   &=\lim_{i\to\infty}
     r(\Phi_i(v))^2\lambda(\Phi_i(v))\\
   &\leq\limsup_{x\to\infty}r(x)^2\lambda(x)
   =A.
\end{aligned}
\]
Since $f(q)=1$ and $\lambda_h(q)=A$ by
Lemma~\ref{lem:smooth-chart}, equality holds at $q$.
Thus $f^2\lambda_h$ attains its maximum $A$ at $q$.

It remains to establish the geodesic lifting property.
Fix $z\in C(Z)$ with
\[
   0<L:=d_C(y,z)<a/2.
\]
By \eqref{eq:marked-convergence}, choose $z_i\in M$
converging to $z$ and set
\[
   L_i:=d_{g_i(0)}(x_i,z_i)\longrightarrow L.
\]
By completeness, there exists a unit-speed minimizing
$g_i(0)$-geodesic
\[
   \sigma_i:[0,L_i]\longrightarrow M
\]
joining $x_i$ to $z_i$. Set
\[
   V_i=E_i^{-1}(\dot\sigma_i(0)).
\]
Since $E_i$ is a linear isometry, $|V_i|=1$.
By the definition of $\Phi_i$,
\[
   \sigma_i(s)
   =\exp_{x_i}^{g_i(0)}(sE_iV_i)
   =\Phi_i(sV_i),
   \qquad 0\leq s\leq L_i.
\]
In particular, $\Phi_i(L_iV_i)=z_i$ for all
sufficiently large $i$, since $L_i<3a/4$.

By compactness of $S^{n-1}$, after passing to a
further subsequence, we may assume that
$V_i\to V$ with $|V|=1$. The radial geodesics
\[
   \gamma_i(s)=sV_i,
   \qquad 0\leq s\leq 3a/4,
\]
converge smoothly to $\gamma(s)=sV$.
Since each $\gamma_i$ is a unit-speed
$h_i(0)$-geodesic and $h_i(0)\to h$ smoothly,
$\gamma$ is a unit-speed $h$-geodesic starting at $q$.
Moreover, $L_iV_i\to LV$. The locally uniform
convergence $\Phi_i\to\pi$ therefore gives
\[
   \pi(\gamma(L))
   =\lim_{i\to\infty}\Phi_i(L_iV_i)
   =\lim_{i\to\infty}z_i=z.
\]
By \eqref{eq:projection}, we obtain
\begin{align}
    L
    =d_C(y,z)\leq d_h(q,\gamma(L))\leq L_h(\gamma|_{[0,L]})=L.\notag
\end{align}
All the inequalities above are therefore equalities.

Since $\pi$ is $1$-Lipschitz and $\gamma$ has unit
speed, for any $0\leq s<t\leq L$ we have
\[
\begin{aligned}
   L=d_C(y,z)
   &\leq d_C(y,\pi(\gamma(s)))+d_C(\pi(\gamma(s)),\pi(\gamma(t)))+d_C(\pi(\gamma(t)),z)\\
   &\leq s+(t-s)+(L-t)=L.
\end{aligned}
\]
Equality must hold throughout. In particular,
\[
   d_C(\pi(\gamma(s)),\pi(\gamma(t)))
   =|s-t|,
   \qquad s,t\in[0,L].
\]
Thus $\pi\circ\gamma$ is a unit-speed minimizing segment from $y$ to $z$. The further subsequence used to obtain $V$ may depend on $z$, but the limiting flow $h(t)$ and the map $\pi$ remain unchanged.
\end{proof}

\section{Infinite ASCR under Positive Sectional Curvature}
\label{sec:positive-ascr}
In this section, we prove that the asymptotic scalar
curvature ratio is infinite under the assumption of
strictly positive sectional curvature at one point.
The proof combines the geometry of the asymptotic cone
with the local splitting structure of the smooth limit.

We first use the geodesic lifting property and the
variation formulas to construct a plane of zero
sectional curvature in the smooth local limit.

\begin{lemma}\label{lem:sec-zero}
In the setting of Lemma~\ref{lem:chart}, assume that
$Z$ is connected and contains at least two points.
Then every neighborhood $W\subset U$ of $q$ contains
two unit-speed $h$-geodesics
\[
    \alpha:[-\varepsilon,\varepsilon]\to W,
    \qquad
    \gamma:[0,L]\to W,
\]
for some $\varepsilon,L>0$, such that
$\alpha(0)=\gamma(0)=q$ and
\begin{equation}\label{eq:sec-radii}
    f(\alpha(s))=1+s,
    \qquad
    f(\gamma(L))=\sqrt{1+L^2}>1.
\end{equation}
Moreover, their initial tangent vectors
$X=\dot\alpha(0)$ and $V=\dot\gamma(0)$ satisfy
\[
    \langle X,V\rangle_h=0,
    \qquad
    {\rm Sec}_h(X,V)=0.
\]
\end{lemma}
\begin{proof}
Write $\pi(q)=y=(1,\eta)$ and choose $0<\delta<\min\{1,\frac{a}{2}\}$ such that $B_h(q,\delta)\subset W$. We first construct the radial geodesic. Fix $0<\varepsilon<\delta$ and set
\[
    y_\pm=(1\pm\varepsilon,\eta).
\]
Since $d_C(y,y_\pm)=\varepsilon$,
Lemma~\ref{lem:chart} gives two unit-speed
$h$-geodesics
\[
    \alpha_\pm:[0,\varepsilon]\to W
\]
starting at $q$ such that
$\pi(\alpha_\pm(\varepsilon))=y_\pm$.

Define $\alpha:[-\varepsilon,\varepsilon]\to W$
by $\alpha(\pm s)=\alpha_\pm(s)$ for
$0\leq s\leq\varepsilon$.
Since $\pi$ is $1$-Lipschitz,
\begin{align}
    2\varepsilon=d_C(y_-,y_+)\leq d_h(\alpha(-\varepsilon),\alpha(\varepsilon))\leq L_h(\alpha)=2\varepsilon.\notag
\end{align}
Thus $\alpha$ is a unit-speed minimizing geodesic,
smooth across $q$.

Since $f$ is $1$-Lipschitz and
$f(\alpha(\pm\varepsilon))=1\pm\varepsilon$,
we obtain
\[
    f(\alpha(s))=1+s,
    \qquad |s|\leq\varepsilon.
\]
Consequently,
\[
    |s|
    =|f(\alpha(s))-f(q)|
    \leq d_C(y,\pi(\alpha(s)))
    \leq |s|.
\]
The cone cosine law \eqref{eq:cone-cosine-law}
therefore implies
\[
    \pi(\alpha(s))=(1+s,\eta).
\]

We next construct the transverse geodesic.
Since $Z$ is connected and contains at least two
points, $\eta$ is not isolated. Choose $\zeta\in Z$
such that
\[
    0<\theta:=d_Z(\eta,\zeta)<\arctan\delta.
\]
Set
\[
    z=\left(\frac{1}{\cos\theta},\zeta\right),
    \qquad L=\tan\theta.
\]
Since $\pi(\alpha(s))=(1+s,\eta)$, the cone cosine
law \eqref{eq:cone-cosine-law} gives
\[
\begin{aligned}
    d_C(\pi(\alpha(s)),z)^2
    &=(1+s)^2+\frac{1}{\cos^2\theta}-2(1+s)\\
    &=s^2+\tan^2\theta\\
    &=s^2+L^2.
\end{aligned}
\]
In particular, taking $s=0$ yields
\[
    d_C(y,z)=L<\delta.
\]
By Lemma~\ref{lem:chart}, there exists a unit-speed
$h$-geodesic $\gamma:[0,L]\to W$ starting at $q$
such that $\pi(w)=z$, where $w=\gamma(L)$.
Consequently,
\[
    f(w)=d_C(o,z)
    =\frac{1}{\cos\theta}
    =\sqrt{1+L^2}>1.
\]
Moreover, since $\pi$ is $1$-Lipschitz,
\begin{equation}\label{eq:distance-lower-bound}
\begin{aligned}
    d_h(\alpha(s),w)^2\geq d_C(\pi(\alpha(s)),z)^2=s^2+L^2,
    \qquad |s|\leq\varepsilon.
\end{aligned}
\end{equation}
Set $X=\alpha'(0)$ and $V=\gamma'(0)$, and let $X_t$
denote the parallel translate of $X$ along $\gamma$.
Define the vector field
\[
    J(t)=\left(1-\frac{t}{L}\right)X_t,
    \qquad 0\leq t\leq L.
\]
For sufficiently small $|s|$, consider the variation
\[
    H(s,t)=\exp_{\gamma(t)}^h(sJ(t)).
\]
Since $J(0)=X$ and $J(L)=0$, we have
\[
    H(0,t)=\gamma(t),\qquad
    H(s,0)=\alpha(s),\qquad
    H(s,L)=w.
\]

Let
\[
    \mathcal E(s)
    =\frac12\int_0^L|\partial_tH(s,t)|_h^2\,dt
\]
be the energy of the variation. By the Cauchy--Schwarz inequality and
\eqref{eq:distance-lower-bound},
\begin{align}
    2L\mathcal E(s)\geq\left(\int_0^L|\partial_tH|_h\,dt\right)^2\geq d_h(\alpha(s),w)^2\geq L^2+s^2.\notag
\end{align}
Since $\gamma$ has unit speed, $\mathcal E(0)=L/2$. Thus
\[
    \mathcal E(s)\geq
    \mathcal E(0)+\frac{s^2}{2L},
\]
which implies
\begin{equation}\label{eq:energy-variation}
    \mathcal E'(0)=0,
    \qquad
    \mathcal E''(0)\geq\frac1L.
\end{equation}
As $\gamma$ is a geodesic, the first variation formula gives
\[
    0=\mathcal E'(0)
    =\left[\langle J,\gamma'\rangle_h\right]_0^L
    =-\langle X,V\rangle_h.
\]
Hence $X$ and $V$ are orthogonal. Since both $X_t$ and $\gamma'(t)$ are parallel along $\gamma$, they form an orthonormal pair for every $t\in[0,L]$.

Set $S=\partial_sH$ and $T=\partial_tH$.
Since the Levi-Civita connection is torsion-free,
we have $D_sT=D_tS$. Moreover, for each fixed $t$,
the curve $s\mapsto H(s,t)$ is a geodesic, so
$D_sS=0$. Commuting covariant derivatives gives
\[
    D_sD_tS
    =D_tD_sS+\operatorname{Rm}_h(S,T)S
    =\operatorname{Rm}_h(S,T)S.
\]

Differentiating
\[
    \mathcal E'(s)
    =\int_0^L\langle D_tS,T\rangle_h\,dt
\]
and using the symmetries of the curvature tensor,
we obtain
\[
\begin{aligned}
    \mathcal E''(0)
    &=\int_0^L\bigl(
       |D_tJ|_h^2
       -\langle\operatorname{Rm}_h(J,\gamma')
       \gamma',J\rangle_h
       \bigr)\,dt.
\end{aligned}
\]
Since $D_tJ=-X_t/L$ and $X_t,\gamma'(t)$ are
orthonormal, it follows from
\eqref{eq:energy-variation} that
\begin{align}
    \frac1L\leq\mathcal E''(0)=\frac1L-\int_0^L
      \left(1-\frac{t}{L}\right)^2
      K_h(X_t,\gamma'(t))\,dt\leq\frac1L,\notag
\end{align}
where the last inequality follows from ${\rm Sec}_h\geq0$.
Thus equality holds throughout. Since the integrand is continuous and nonnegative, we conclude that
\[
    K_h(X_t,\gamma'(t))=0,
    \qquad 0\leq t\leq L.
\]
In particular, taking $t=0$ yields
\[
    K_h(X,V)=0.
\]
This completes the proof.
\end{proof}

\begin{lemma}\label{lem:sec-holonomy}
Let $(U,h(t))_{t\in[-1,0]}$ be a possibly incomplete
Ricci flow with nonnegative curvature operator.
Then every point of $(U,h(0))$ admits a neighborhood
isometric to a Riemannian product
\[
    (U_0,h_0)\times(U_1,h_1)\times\cdots\times(U_k,h_k),
\]
where $(U_0,h_0)$ is a possibly trivial flat factor
and each $(U_i,h_i)$, $i\geq1$, is irreducible and
nonflat. Moreover, each nonflat factor is either
locally symmetric or has strictly positive sectional
curvature.
\end{lemma}

\begin{proof}
Write $h=h(0)$. By Hamilton's strong maximum principle \cite[Theorem~A.7]{ascr-KL}, the image of the curvature operator $\mathcal R_h$ is a parallel subbundle of $\Lambda^2TU$.
Under the natural identification $\Lambda^2T_xU\simeq\mathfrak{so}(T_xU)$, we claim that
\begin{equation}\label{eq:sec-holonomy}
    \operatorname{Im}\mathcal R_h(x)
    =\mathfrak{hol}_x(h).
\end{equation}
Indeed, by the Ambrose--Singer theorem \cite{AS},
the restricted holonomy algebra is spanned by curvature
endomorphisms parallel transported to $x$.
Since $\operatorname{Im}\mathcal R_h$ is parallel,
all such endomorphisms belong to
$\operatorname{Im}\mathcal R_h(x)$.
Conversely, the curvature endomorphisms at $x$
already span this image.

The local de Rham decomposition theorem \cite{Galaev} gives the asserted product decomposition. Since both the connection and the curvature operator split accordingly, \eqref{eq:sec-holonomy} holds
on each factor.

Let $E$ be an irreducible nonflat factor that is not locally symmetric. By the Berger--Simons holonomy theorem \cite[Theorem~1.1]{ascr-Ni}, the restricted holonomy group of $E$ acts transitively on the unit sphere in $T_eE$. Taking the tangent space to the orbit of a unit vector $X\in T_eE$ gives
\[
    \mathfrak{hol}_e(E)X=X^\perp.
\]

Suppose that $K_E(X,Y)=0$ for some orthonormal
vectors $X,Y\in T_eE$. Since $\mathcal R_E\geq0$,
we obtain
\[
    X\wedge Y\in\ker\mathcal R_E
    =(\operatorname{Im}\mathcal R_E)^\perp
    =\mathfrak{hol}_e(E)^\perp.
\]
Consequently,
\[
    \langle BX,Y\rangle=0
    \qquad\text{for every }B\in\mathfrak{hol}_e(E).
\]
However, $Y\in X^\perp=\mathfrak{hol}_e(E)X$,
so there exists $B\in\mathfrak{hol}_e(E)$ such that
$BX=Y$, a contradiction.
Hence ${\rm Sec}_E>0$.
\end{proof}
We are now ready to prove the main result of this section by combining the preceding two lemmas with the weighted curvature estimate \eqref{eq:max}.
\begin{theorem}\label{thm:sec-infinite}
Let $(M^n,g(t))_{t\in I}$, $n\geq3$, be a complete noncompact ancient Ricci flow with nonnegative curvature operator and bounded curvature on compact time intervals. Suppose that there exist $t_0\in I$ and $x_0\in M$ such that
\[
    {\rm Sec}_{g(t_0)}(\sigma)>0
    \qquad\text{for every two-plane }
    \sigma\subset T_{x_0}M.
\]
Then, for every $p\in M$,
\[
    \operatorname{ASCR}(g(t_0))
    =\limsup_{x\to\infty}
    d_{g(t_0)}(p,x)^2R(x,t_0)
    =+\infty.
\]
In particular, if ${\rm Sec}_{g(t)}>0$ for all $t\in I$,
then $\operatorname{ASCR}(g(t))=+\infty$
for every $t\in I$.
\end{theorem}

\begin{proof}
Set $t_0=0$ by time translation and write $g=g(0)$. Lemma \ref{ascr:propagate} tells us that ${\rm Sec}_g>0$.
Suppose $\operatorname{ASCR}(g)<\infty$ and Theorem \ref{thm:positive-ascr} yields $0<A<\infty$.

Take the limit of Lemmas~\ref{lem:smooth-chart}
and~\ref{lem:chart}. By \eqref{eq:max}, the $1$-Lipschitz function
$f=d_C(o,\pi(\cdot))$ satisfies
\[
    f^2\lambda_h\leq A,\qquad \lambda_h(q)=A.
\]
Theorem~\ref{thm:nontrivial-link} allows us to apply
Lemma~\ref{lem:sec-zero} inside a product neighborhood from
Lemma~\ref{lem:sec-holonomy}. Since $w=\gamma(L)$ satisfies
$f(w)>1$, it suffices to prove $\lambda_h(w)\geq A$.

Since the curvature operator splits into factor blocks and
a zero mixed block, some irreducible nonflat factor $E$
realizes $A$. Write the product as 
$$E\times F,\qquad q=(e_0,b_0),\qquad \lambda_E(e_0)=A.$$
If $E$ is locally symmetric, then
$\nabla\operatorname{Rm}_E=0$ implies $\lambda_E\equiv A$,
so $\lambda_h(w)\geq A$ as claimed.

Otherwise ${\rm Sec}_E>0$ by Lemma~\ref{lem:sec-holonomy}.
On the slice $P=\{e_0\}\times F$ we have
\begin{equation}\label{eq:sec-slice}
    \lambda_h(e_0,b)\geq\lambda_E(e_0)=A,\qquad
    f(e_0,b)\leq1 .
\end{equation}
Write $\alpha=(\alpha_E,\alpha_F)$ and let
$v_s=(e_0,\alpha_F(s))\in P$. For small $s>0$,
\[
    s\leq f(\alpha(s))-f(v_s)
    \leq d_h(\alpha(s),v_s)
    \leq s|X_E| .
\]
The last bound follows by traversing $\alpha_E$ at constant
speed $|X_E|$ with the $F$-coordinate fixed.
Since $|X|=1$, we get $X=X_E$.
Hence $X\perp V_E$ by Lemma~\ref{lem:sec-zero}.

If $V_E\ne0$, the product curvature formula gives
$$0={\rm Sec}_h(X,V)=|V_E|^2{\rm Sec}_E(X,\frac{V_E}{|V_E|})>0.$$
Thus $V_E=0$, so $\gamma_E$ is constant and $w\in P$.
By \eqref{eq:sec-slice}, $\lambda_h(w)\geq A$
also in this case.

Combining \eqref{eq:sec-radii} and \eqref{eq:max} gives
\[
    1<\sqrt{1+L^2}=f(w)
    \leq\sqrt{\frac{A}{\lambda_h(w)}}\leq1 .
\]
This contradiction proves $\operatorname{ASCR}(g)=+\infty$.
\end{proof}

\section{Classification of Ancient Flows with $\mathcal{R}\geq0$}
\label{sec:classification}
In this section, we classify complete noncompact ancient
Ricci flows with nonnegative curvature operator and finite
ASCR at some time. We begin with a splitting of the
universal cover that preserves the ASCR on the transverse
factor.

\begin{lemma}\label{lem:transverse}
Let $(M^n,g(t))_{t\in I}$, $n\geq2$, be a complete noncompact ancient Ricci flow with nonnegative curvature operator and bounded curvature on each time slice. Suppose that $0\in I$, $g=g(0)$ is nonflat and
$\operatorname{ASCR}(g)<\infty$.
Then the universal cover splits isometrically as
$$
    (\widetilde M,\widetilde g(0))
    =(\mathbb R^k,g_{\mathrm E})\times(N^m,h(0)),
    \qquad k+m=n,
$$
where $N$ is complete, simply connected, noncompact
and nonflat. Moreover,
$$\operatorname{ASCR}(h(0))=\operatorname{ASCR}(g)<\infty.$$
\end{lemma}

\begin{proof}
Since $\operatorname{ASCR}(g)<\infty$ and the curvature operator is nonnegative, we have
$$0\leq K_g\leq\frac12 R_g\longrightarrow0$$
at infinity. By the soul theorem \cite{CG} and the rigidity theorem of
Guijarro-Petersen \cite[Theorem~1.1]{GP}, $M$ has a compact
flat soul $S$. Set $k=\dim S$ and let $P:\widetilde M\to M$ be the universal covering map. Since $S\hookrightarrow M$ is a homotopy equivalence, $\widetilde S=P^{-1}(S)$ is the universal
cover of $S$ which is connected. Thus $\widetilde S$ is isometric to
$\mathbb R^k$.

We claim that every straight line in $\widetilde S$
is a line in $\widetilde M$.
Indeed, let $p,q\in\widetilde S$ and let $\sigma$
be a minimizing geodesic in $\widetilde M$ joining them.
Since $P$ is a local isometry, $P\circ\sigma$ is a
geodesic in $M$ with endpoints in $S$.
By total convexity of $S$, we have
\[
    P\circ\sigma\subset S,
    \qquad\text{and hence}\qquad
    \sigma\subset\widetilde S.
\]
Consequently,
\[
    d_{\widetilde S}(p,q)
    \leq L(\sigma)
    =d_{\widetilde M}(p,q)
    \leq d_{\widetilde S}(p,q).
\]
Thus the intrinsic and ambient distances on
$\widetilde S$ coincide.
Since $\widetilde S$ is isometric to $\mathbb R^k$,
every straight line in $\widetilde S$ is globally
minimizing in $\widetilde M$.

Since $\operatorname{Ric}_{\widetilde g(0)}\geq0$,
we may apply the Cheeger--Gromoll splitting theorem
\cite{Split} successively along $k$ orthogonal coordinate
lines in $\widetilde S$. At each step, the associated
Busemann function restricts to the corresponding linear
coordinate on $\widetilde S$, leaving the remaining
orthogonal directions in the complementary factor.
Consequently,
\[
    (\widetilde M,\widetilde g(0))
    =(\mathbb R^k,g_{\mathrm E})\times(N^m,h(0)),
    \qquad
    \widetilde S=\mathbb R^k\times\{o\}.
\]
For $k=0$, take $N=\widetilde M$.

Fix $p\in S$ and write $x=P(v,y)$.
By lifting curves from $x$ to $S$ and using the product
distance formula, we obtain
\[
    d_g(x,S)
    =d_{\widetilde g(0)}((v,y),\widetilde S)
    =d_{h(0)}(o,y).
\]
The triangle inequality therefore gives
\begin{equation}\label{eq:transverse-distance}
    d_{h(0)}(o,y)
    \leq d_g(p,x)
    \leq d_{h(0)}(o,y)+\operatorname{diam}_g S.
\end{equation}
In particular, $N$ is noncompact, since otherwise
$M$ would be bounded and hence compact by completeness.

By \eqref{eq:transverse-distance}, $x\to\infty$ if and
only if $y\to\infty$, and
\[
    \frac{d_g(p,x)}{d_{h(0)}(o,y)}
    \longrightarrow1.
\]
Since 
$$R_g(x)=R_{\widetilde g(0)}(v,y)=R_{g_{\mathrm E}}(v)+R_{h(0)}(y)=R_{h(0)}(y),$$
we conclude that
\[
    \operatorname{ASCR}(h(0))
    =\operatorname{ASCR}(g)<\infty.
\]
Completeness, simple connectivity and nonflatness of $N$ follow from the product decomposition.
\end{proof}
The splitting obtained in Lemma~\ref{lem:transverse}
holds at a single time. We next show that it persists
backward along the Ricci flow.
\begin{lemma}\label{lem:backward}
The isometric splitting obtained in Lemma~\ref{lem:transverse} persists backward in time. More precisely, under the same product identification
$\widetilde M=\mathbb R^k\times N$, we have
\[
    \widetilde g(t)=g_{\mathrm E}+h(t),
    \qquad t\leq0,
\]
where $(N,h(t))_{t\leq0}$ is a complete ancient Ricci flow
with nonnegative curvature operator and bounded curvature
on compact time intervals.
\end{lemma}

\begin{proof}
Assume $k>0$, since the case $k=0$ is immediate.
Every Euclidean isometry acting trivially on $N$ preserves
$\widetilde g(0)$. By Kotschwar's backward uniqueness theorem
\cite[Theorem~2]{Ko} on each $[-T,0]$, it preserves
$\widetilde g(t)$ for every $t\leq0$.

Translations remove dependence on $v$, and orthogonal
invariance eliminates mixed terms and makes the Euclidean
block scalar. Thus
\[
    \widetilde g(t)=h(t)+a(y,t)^2g_{\mathrm E},
    \qquad a>0.
\]
The slice $\{0\}\times N$ is the fixed set of the reflection
$v\mapsto-v$, hence is complete and totally geodesic.

For unit vectors $W$ tangent to $N$ and $U$ tangent to
$\mathbb R^k$, the mixed curvature formula gives
$$0\leq {\rm Sec}_{\widetilde g(t)}(W,U)=-\frac{\operatorname{Hess}_{h(t)}a(W,W)}{a}.$$
Thus $a(\cdot,t)$ is positive and concave along every complete
geodesic in $N$. Such a function on $\mathbb R$ is constant,
so $a$ depends only on time.

Note that
$$
\frac{\partial\widetilde g}{\partial t}
=\frac{\partial h}{\partial t}
+\frac{d}{dt}(a(t)^2)g_{\mathrm E},\quad \operatorname{Ric}_{\widetilde g(t)}
=\operatorname{Ric}_{h(t)}
+\operatorname{Ric}_{a(t)^2g_{\mathrm E}}.
$$
Since $\operatorname{Ric}_{a(t)^2g_{\mathrm E}}=0$, we get
$$\frac{\partial h}{\partial t}=-2\operatorname{Ric}_{h(t)},\quad \frac{d}{dt}(a(t)^2)=0.$$
Recall that $a(\cdot,0)=1$, the splitting follows. The Ricci flow equation and curvature bounds restrict to $N$.
\end{proof}
We are now ready to establish the classification theorem. The key step is to combine Lemma~\ref{lem:sec-holonomy} with Theorem~\ref{thm:sec-infinite} to reduce the nonflat case to dimension two.
\begin{theorem}\label{thm:classification}
Let $(M^n,g(t))_{t\in I}$, $n\geq2$, be a complete noncompact ancient Ricci flow with nonnegative curvature operator and bounded curvature on each time slice. If
$\operatorname{ASCR}(g(t_0))<\infty$ for some $t_0\in I$,
then the flow is flat or, up to parabolic rescaling and time
translation, is isometric to
\begin{equation}\label{eq:cigar-quotient}
    \bigl(\mathbb R^{n-2}\times\mathbb R^2,\,
    g_{\mathrm E}+g_{\mathrm{cig}}(t)\bigr)/\Gamma,
    \qquad
    g_{\mathrm{cig}}(t)
    =\frac{|dz|^2}{e^{4t}+|z|^2}.
\end{equation}
Here $\Gamma$ acts by isometries on each factor, freely, properly discontinuously and cocompactly on the Euclidean factor. Conversely, flat flows and all quotients \eqref{eq:cigar-quotient} have zero ASCR at every time.
\end{theorem}

\begin{proof}
By translating in time and using the assumptions of the theorem, we can assume $\operatorname{ASCR}(g(0))<\infty$. If $g(0)$ is flat, then from \eqref{eq:curvature-comparison}, we have
$$0\leq |{\rm Rm}|(x,t)\leq R(x,t)\leq R(x,0)=0,\qquad t\leq0.$$
Together with the forward uniqueness in \cite{CZ}, we obtain 
$$ |{\rm Rm}|(x,t)\equiv 0 \quad \text{at}\quad (x,t)\in M\times I.$$

If $g(0)$ is nonflat, then applying Lemmas~\ref{lem:transverse} and~\ref{lem:backward}, the universal cover splits as
$$(\widetilde M,\widetilde g(t))=(\mathbb R^k,g_{\mathrm E})\times(N^m,h(t)),\qquad k+m=n,$$
and $N$ is complete, simply connected, noncompact and nonflat manifold
with $\operatorname{ASCR}(h(0))<\infty$. $h(t)$ is a complete ancient Ricci flow on $N$ with nonnegative curvature operator.

We claim that $(N,h(0))$ is irreducible.
Otherwise, by the global de Rham theorem, 
$$(N,h(0)=(N_1,h_{1})\times (N_2,h_{2})$$
with both factors of positive dimension and, without loss of generality, $N_1$ is noncompact.
For fixed $y_2\in N_2$, letting $y_1\to\infty$, note that the curvature operator of $h(t)$ is nonnegative and $\operatorname{ASCR}(h(0))<\infty$, it follows that
$$0\leq R_{h_2}(y_2) \leq R_{h_1}(y_1)+R_{h_2}(y_2)=R_{h(0)}(y_1,y_2)\longrightarrow0 .$$
Hence $(N_2,h_{2})$ is flat. Being complete and simply connected,
it is Euclidean and therefore noncompact. Now we fix $y_1\in N_1$, letting $y_2\to\infty$, similar to $N_{1}$, we get $(N_1,h_{1})$ is flat, which contradicts to $N$ is nonflat.

Local symmetry would make $\nabla{\rm Rm}=0$, thus $R_{h(0)}$ is a constant, contradicting
nonflatness and decay. Then, $N$ is a local nonsymmetric space. Since $N$ is simply connected, its restricted holonomy is irreducible. Hence, Lemma \ref{lem:sec-holonomy} gives 
$${\rm Sec}_{h(0)}>0.$$



If $m\geq3$, Theorem~\ref{thm:sec-infinite} would imply
\[
    \operatorname{ASCR}(h(0))=+\infty,
\]
contrary to Lemma~\ref{lem:transverse}.
Hence $m=2$ and
\[
    (\widetilde M,\widetilde g(t))
    =(\mathbb R^{n-2},g_{\mathrm E})\times(N^2,h(t)).
\]

On $(N^2,h(t))$, we know that the scalar curvature satisfies
$$\partial_t R_h=\Delta_hR_h+R_h^2,$$
and $R_h>0$. Otherwise if there exist $(y_{0},t_{0})$ such that $R(y_{0},t_{0})=0$, then by the strong maximum principle and forward uniqueness \cite{CZ}, we get $R_h(\cdot,0)\equiv 0$, which contradicts to $(N,h(0))$ is nonflat. The ancient Harnack inequality in Lemma \ref{lem:ancient-harnack} gives
\[
    0<R_h(y,t)\leq R_h(y,0)
    \leq\sup_N R_h(\cdot,0)<\infty .
\]

By the Uniformization Theorem,since $N$ is noncompact, $N$ is conformally the plane $\mathbb{C}$ or the disk $\mathbb{D}$.
The disk admits a nonconstant positive harmonic function,
which would pull back to one on $N$ by conformal invariance,
contrary to Yau's Liouville theorem \cite{Yau}. Thus 
$$N\cong_{\rm conf}\mathbb{C}.$$
Since the dimension of $N$ is $2$, we have $\partial_t h=-R_hh$, the conformal structure is fixed. In a single global coordinate $z\in\mathbb C$, for a smooth function $u$, we have
$$h(t)=u(z,t)|dz|^2.$$
Under a conformal transformation, scalar curvature satisfie $R_{h}=-\frac{1}{u}\Delta_{\mathbb R^2}\log u$, thus we have
$$\partial_tu=\Delta_{\mathbb R^2}\log u .$$

Each time slice has infinite area.
Indeed, fix a unit-speed ray $\sigma$ at that time and put
$r_j=3^j$, $x_j=\sigma(r_j)$, $j\geq1$.
The balls $B(x_j,\frac{r_j}{3})$ are disjoint.
Since
\[
    B(\sigma(0),1)\subset B(x_j,2r_j),
\]
Bishop--Gromov comparison gives
\[
    \operatorname{Area}B(x_j,\frac{r_j}{3})
    \geq\frac1{36}
    \operatorname{Area}B(\sigma(0),1).
\]
Summing over $j$ yields $\operatorname{Area}(N,h(t))=\infty$.

By Chu \cite[Proposition~2.5, Remark~3.3 and Theorem~3.4]{Chu},
the flow is Type~II and its circumference at infinity is finite
and equals its width.

The ancient, infinite-area case of Daskalopoulos and
\v Se\v sum \cite[Theorem~1.1 and Remark~(iv)]{DS} now gives
\[
    u(z,t)=
    \frac{2}{\beta\bigl(|z-z_0|^2+\delta e^{2\beta t}\bigr)},
    \qquad \beta,\delta>0 .
\]
The formula extends to $t=0$ by continuity.
In the coordinate $\zeta=\frac{(z-z_0)}{\sqrt{\delta}}$, the
rescaled flow satisfies
\[
    \frac{\beta}{2}h\left(\frac{2t}{\beta}\right)
    =\frac{|d\zeta|^2}{e^{4t}+|\zeta|^2}
    =g_{\mathrm{cig}}(t).
\]
Dilating the Euclidean coordinates absorbs the same rescaling
on the flat factor. Forward uniqueness \cite{CZ} extends the
product formula to all later times in the rescaled interval.

Let $\Gamma$ denote the group of deck transformations.
Since the cigar has strictly positive curvature and the
Euclidean factor is flat, we have
\[
    \ker\operatorname{Ric}_{\widetilde g(t)}
    =T\mathbb R^{n-2}.
\]
Every deck transformation preserves the Ricci tensor
and hence preserves this distribution and its orthogonal
complement. Consequently, each $\gamma\in\Gamma$ has
the form
\[
    \gamma(v,z)=(A_\gamma(v),\phi_\gamma(z)),
\]
where $A_\gamma$ and $\phi_\gamma$ are isometries
of the Euclidean and cigar factors, respectively.

Recall from the proof of Lemma~\ref{lem:transverse}
that the lifted soul is given by
\[
    \widetilde S=\mathbb R^{n-2}\times\{o\}.
\]
Since every deck transformation preserves $\widetilde S$,
we have $\phi_\gamma(o)=o$.
Restricting the deck action to $\widetilde S$, we obtain
a free and properly discontinuous action on
$\mathbb R^{n-2}$ with
\[
    \mathbb R^{n-2}/\Gamma\cong S.
\]
The compactness of $S$ therefore implies that this
action is cocompact.

It remains to determine the isometry group of the cigar.
For the normalized cigar metric
\[
    g_{\mathrm{cig}}(t)
    =\frac{dx^2+dy^2}{e^{4t}+x^2+y^2},
\]
write $r=\sqrt{x^2+y^2}=|z|$ and
$u=(e^{4t}+r^2)^{-1}$, so that
$g_{\mathrm{cig}}(t)=u|dz|^2$.
By radial integration and the conformal curvature formula
$R=-u^{-1}\Delta_{\mathbb R^2}\log u$, we obtain
\begin{equation}\label{eq:cigar-decay}
\begin{aligned}
    s&=d_{g_{\mathrm{cig}}(t)}(0,z)
      =\operatorname{arsinh}(e^{-2t}|z|),\\
    R_{\mathrm{cig}}(z,t)
      &=\frac{4e^{4t}}{e^{4t}+|z|^2}
      =4\operatorname{sech}^2s .
\end{aligned}
\end{equation}
It follows that the scalar curvature attains its unique
maximum at the origin.
Since every isometry
$\phi:(\mathbb R^2,g_{\mathrm{cig}}(t))
\to(\mathbb R^2,g_{\mathrm{cig}}(t))$
preserves the scalar curvature, we have $\phi(0)=0$.
Moreover, its differential at the origin satisfies
\[
    d\phi_0\in O(2),
\]
since $g_{\mathrm{cig}}(t)|_0=e^{-4t}g_{\mathrm E}$.
Conversely, every orthogonal transformation preserves
the cigar metric. Since an isometry of a connected
Riemannian manifold is uniquely determined by its value
and differential at one point, we conclude that
\[
    \operatorname{Isom}(\mathbb R^2,g_{\mathrm{cig}}(t))
    =O(2).
\]
Consequently, the second components of the deck
transformations define a homomorphism
\[
    \rho:\Gamma\longrightarrow O(2),
    \qquad
    \rho(\gamma)=\phi_\gamma.
\]
Thus the deck action takes the form
\[
    \gamma(v,z)=(A_\gamma(v),\rho(\gamma)z),
\]
and hence
\[
    (M,g(t))\cong
    \bigl(\mathbb R^{n-2}\times\mathbb R^2,\,
    g_{\mathrm E}+g_{\mathrm{cig}}(t)\bigr)/\Gamma.
\]


Conversely, every such action preserves the product flow and is
free and properly discontinuous by its Euclidean component.
The quotient is complete and inherits the curvature bounds
and nonnegative curvature operator. We define
$$S_0=\big(\mathbb R^{n-2}\times\{0\}\big)/\Gamma.$$
And $S_0$ is compact by cocompactness of $\gamma$. For $x=[v,z]$ and $p\in S_0$, lifting paths
as in \eqref{eq:transverse-distance} gives
\[
    s=d_{g(t)}(x,S_0)
    \leq d_{g(t)}(p,x)
    \leq s+\operatorname{diam}_{g(t)} S_0 .
\]
Since $s$ is unbounded, the quotient is noncompact.
Moreover, $s\to\infty$ as $x\to\infty$, so
\eqref{eq:cigar-decay} gives
\[
    0\leq d_{g(t)}(p,x)^2R(x,t)
    \leq4\bigl(s+\operatorname{diam}_{g(t)} S_0\bigr)^2
          \operatorname{sech}^2s
    \longrightarrow0 .
\]
Consequently,
\[
    \operatorname{ASCR}(g(t))=0
    \qquad\text{for every }t\in I.
\]
Flat flows have zero ASCR as well.
Since finiteness at any one time forces one of these models,
all other flows have infinite ASCR at every time.
\end{proof}

${}$

\textbf{Acknowledgments.}\ \ 
 The first author is supported by the China Postdoctoral Science Foundation (2026M793350). The second author is funded by the Shanghai Institute for Mathematics and Interdisciplinary Sciences (SIMIS) under grant number SIMIS-ID-2025-AD. 

 ${}$


 

\end{document}